\documentclass[11pt,a4paper]{article}
\usepackage[margin=27mm,top=24mm,bottom=26mm,headheight=14pt,headsep=13pt]{geometry}
\usepackage[T1]{fontenc}
\usepackage{lmodern,amsmath,amssymb,amsthm,microtype}
\usepackage{enumitem,fancyhdr,tikz}
\usetikzlibrary{arrows.meta}
\usepackage{hyperref}
\definecolor{link}{RGB}{18,77,102}
\hypersetup{colorlinks=true,linkcolor=link,citecolor=link,urlcolor=link,
 pdftitle={The avoidability indices of formulas},
 pdfauthor={Pascal Ochem}}
\setlist{itemsep=2pt,topsep=5pt,leftmargin=1.65em}
\newtheorem{theorem}{Theorem}
\newtheorem{lemma}{Lemma}
\newtheorem{corollary}{Corollary}
\newcommand{\eps}{\varepsilon}
\newcommand{\rank}{\operatorname{rk}}
\newcommand{\E}{\mathcal E}
\newcommand{\lglog}{\log_2\log_2}
\title{\vspace{-2.4em}\LARGE\bfseries The avoidability indices of formulas}
\author{Pascal Ochem\thanks{This work is supported by the ANR project CADO (ANR-24-CE48-3758-01).}\\[3pt]
  \small LIRMM, Université de Montpellier, CNRS, Montpellier, France\\[-2pt]
  \small\texttt{ochem@lirmm.fr}}
\date{}
\begin{document}
\maketitle
\vspace{-2.1em}
\begin{abstract}
Every integer greater than one is the avoidability index of a formula.
We first construct a family $K_n$ on $4n+2$ variables
and prove that $\lambda(K_n)=\log_2\log_2 n+O(1)$. By encoding an
explicit infinite word avoiding $K_n$, we obtain a formula of any
prescribed index $q\ge2$ together with a morphic word on $q$ letters
avoiding it. We also prove that finite indices are unbounded even
when every fragment consists of three distinct variables and each
variable occurs at most four times in the entire formula.
\end{abstract}

\section{Introduction}

An \emph{alphabet} is a finite nonempty set. Words are finite or
infinite to the right. A \emph{factor} is a finite contiguous subword.
Write $\eps$ for the empty word, $|u|$ for the length of a finite
word $u$, and $\Sigma^*$ for the set of finite words on $\Sigma$,
including $\eps$.

A \emph{formula} $F$ is a finite nonempty set of nonempty finite words,
called its \emph{fragments}, over an alphabet $\mathcal V$ of
\emph{variables}. We take $\mathcal V$ to consist of the variables
that occur. A \emph{morphism} $f\colon\mathcal V^*\to\Sigma^*$ is
specified by a word $f(X)$ for each variable $X$ and extended by
concatenation, with $f(\eps)=\eps$. It is \emph{nonerasing} if every
$f(X)$ is nonempty. An \emph{occurrence} of $F$ in a word $w$ on
$\Sigma$ is a single nonerasing morphism $f$ for which $f(P)$ is a
factor of $w$ for every $P\in F$. The factors may overlap and may
occur in any order. 

A word \emph{avoids} $F$ if it contains no occurrence of $F$. The
\emph{avoidability index} $\lambda(F)$ is the least size of an alphabet
on which some infinite word avoids $F$. If no such alphabet exists,
$F$ is \emph{unavoidable} and $\lambda(F)=\infty$. Otherwise $F$ is
\emph{avoidable}. Every formula occurs in the infinite word on one
letter, so every finite index is at least two.

A \emph{cut} in a finite word is a position between letters, including
the two ends. Its coordinate is the number of letters to its left.
A morphism is \emph{$d$-uniform} if each letter has an image of length
$d$. A \emph{coding} is a $1$-uniform morphism.

Clark \cite[Chapter~4]{clark} proved that
$\{AB,BA,AC,BC,CDA,DCD\}$ has index five. In Section~4.5 of his
thesis he asked about index six and suggested that every integer
greater than one might occur as an index. I \cite{reversal} proved unboundedness when
reversal is allowed. We answer Clark's question for ordinary formulas.

\begin{theorem}\label{th:bounds}
The formulas $K_n$ defined in Section~\ref{sec:family} satisfy, for all
integers $n\ge3$,
\[
  \lglog n-2 < \lambda(K_n) < \lglog n+74 .
\]
\end{theorem}

\begin{theorem}\label{th:exact}
For each integer $q\ge2$, one can effectively construct a formula of
avoidability index exactly $q$ and an infinite word on $q$ letters
avoiding it. The word is a letter-to-letter image of a fixed point of
a $2$-uniform morphism.
\end{theorem}

\begin{theorem}\label{th:triples}
Every formula $F$ can be transformed into a formula $F'$ such that
$F'$ is avoidable if and only if $F$ is avoidable, and
$\lambda(F')\ge\lambda(F)$. Every fragment of $F'$ consists of three
distinct variables, and each variable occurs at most four times in $F'$.
\end{theorem}

Theorem~\ref{th:bounds} already gives unbounded finite indices.
For Theorem~\ref{th:exact} we encode the infinite word used in the
upper bound. Applying Theorem~\ref{th:triples} directly to $K_n$
shows that the two restrictions in that theorem together still
allow arbitrarily large finite indices.

\newpage
\section{A family of formulas}\label{sec:family}

Fix an integer $n\ge3$. Take two variables $G,H$ and $n$ quadruples
$(X_i,L_i,T_i,R_i)$, all $4n+2$ variables being distinct. Put
\[
 B=X_1\cdots X_n,\qquad
 \E=\{B\}\cup\{L_iT_iR_i:1\le i\le n\}.
\]
With $B$ abbreviating a word of variables, define
\begin{equation}\label{eq:family}
 K_n=\{X_iT_iX_i:1\le i\le n\}\ \cup\ \{EGEHE:E\in\E\}.
\end{equation}
There are $2n+1$ fragments. The same $G,H$ are used for every $E$.
In a Zimin word this forces all words in $\E$ to have the same image.
To build occurrences on small alphabets, we will choose a common
image that can be partitioned into $n$ pieces with a suitable
repetition property.

\subsection{A short proof of avoidability}\label{sec:zimin}

For distinct letters $z_1,z_2,\ldots$, define the \emph{Zimin words}
by $Z_0=\eps$ and $Z_j=Z_{j-1}z_j Z_{j-1}$ for $j\ge1$.
We use Zimin's characterization \cite{zimin} in its formulation for
formulas \cite[Theorem~1.3]{cmr}. A formula with $v$
variables is unavoidable if and only if it occurs in $Z_v$.
Equivalently, it is unavoidable if and only if it occurs in some
$Z_j$ with $j\ge1$. Indeed, $\{Z_j\}$ is itself unavoidable by the same theorem,
and occurrences compose by substitution.

The \emph{rank} $\rank(u)$ of a nonempty factor of a Zimin word is the
largest $i$ for which $z_i$ occurs in $u$. By the recursion, the letter
of largest index in $u$ occurs exactly once. Thus in a factor $xtx$
with $x,t$ nonempty, the largest index must be in $t$, whence
$\rank(x)<\rank(t)$. Also, consecutive occurrences of letters of
index greater than $d$ have precisely $Z_d$ between them.

Suppose $K_n$ occurs in a Zimin word. For this argument write each
variable for its image. Put $d=\max_{E\in\E}\rank(E)$. Applying the rank inequality to
$EGE$ and $EHE$ shows that both $G$ and $H$ have rank greater than $d$.
Let $u$ be the suffix of $G$ after its last letter of index greater
than $d$, and $v$ the prefix of $H$ before its first such letter.
Looking at $GEH$ inside each $EGEHE$, we obtain
\[
                         uEv=Z_d\qquad(E\in\E).
\]
Cancelling $u$ and $v$ gives $B=L_iT_iR_i$ for every $i$. But
$X_iT_iX_i$ gives $\rank(X_i)<\rank(T_i)\le\rank(B)$ for every
$i$. This contradicts $B=X_1\cdots X_n$, proving avoidability.

\subsection{How to obtain an occurrence}\label{sec:pieces}

Two copies of a word $x$ are \emph{separated} if they form a factor
$xtx$ with $t\ne\eps$. We say that a factor \emph{recurs} in a word
if it occurs infinitely often. A \emph{partition} of a finite word is
a factorization into nonempty consecutive pieces. The empty word has
a partition into zero pieces.

\begin{lemma}\label{lem:pieces}
Suppose a factor $U$ recurs in $w$ and admits a partition into $n$
pieces, each of which has two separated copies in $U$. Then $K_n$
occurs in $w$.
\end{lemma}
\begin{proof}
Write $U=x_1\cdots x_n$ and assign $X_i=x_i$. For each $i$, choose
a factor $x_i t_i x_i$ of $U$ with $t_i\ne\eps$. Assign $T_i=t_i$
and cut $U=L_i t_i R_i$ at that occurrence of $t_i$. Both outside
words are nonempty because of the two copies of $x_i$. The chosen
copies need not use the position of $x_i$ in the partition.
Every $E\in\E$ now has image $U$. Take three copies of $U$ in $w$
with nonempty gaps and use the two gaps for $G$ and $H$.
\end{proof}

\newpage
\section{The lower bound}\label{sec:lower}

Call a nonempty word \emph{good} if each letter occurring in it has
two separated copies in it. A nonempty word that is not good has a
letter occurring just once or just twice in adjacent positions.
Removing this run leaves a left and a right part, each possibly
empty, on a smaller alphabet.

First, a good factor of length at least $n$ always exists in a sufficiently
long word on a fixed alphabet. Indeed, put $N_1=n$ and
$N_j=2N_{j-1}+2$ for $j>1$. Every word of length $N_j$ on at most
$j$ letters contains such a factor. For $j=1$ this uses $n\ge3$.
For $j>1$, if the whole word is not good, the removal just described
leaves a side of length at least $N_{j-1}$. Apply induction.

The main issue is that the good factor may be longer than $n$.
We need to group some of its letters into pieces that still have
separated copies. The next lemma allows single letters as exceptions,
since goodness will take care of them at the end.

\begin{lemma}\label{lem:partition}
Let $k\ge1$, set $m=2^k$, and suppose $n\ge 2^{4m}$.
For $0\le j\le k$, let $V$ be a finite word on at most $j$ letters with
no good factor of length at least $n$. Then $V$ has a partition into
at most
\[
                         2^j n/m-2
\]
pieces, each of which is a single letter or has two separated copies
in $V$.
\end{lemma}
\begin{proof}
We induct on $j$. For $j=0$ the word is empty and $n/m\ge2$.
Suppose $j\ge1$.

If $|V|\ge n$, the whole word cannot be good. Remove the one or two
occurrences of a letter as above. Apply induction to the two sides,
then put the removed letters back as singletons. This uses at most
\[
                2(2^{j-1}n/m-2)+2=2^j n/m-2
\]
pieces. Each separated pair found in a side remains separated in $V$.

If $|V|<n$, set $r=2m/2^j$. This is an integer between $2$ and $m$.
Read $V$ from the left in blocks of length $r$, leaving a tail of
length less than $r$. Keep each block that occurs at least three
times in this list of blocks. Its first and last copies are separated
by at least one full block. Split all other blocks and the tail into
single letters. There are at most $j^r$ different blocks, so at most
$2j^r$ blocks are split. Each split adds $r-1$ pieces. The total is
at most
\[
           n/r+2(r-1)j^r+r-1\ \le\ 2n/r-2=2^j n/m-2.
\]
For the inequality, $\log_2 j\le 2^{j-1}$ gives $r\log_2 j\le m$, so $j^r\le2^m$.
Since $r\le m$ and $m\ge2$,
\[
  r\bigl(2(r-1)j^r+r+1\bigr)
   \le 4m^2 2^m\le 2^{4m}\le n.
\]
Here the second inequality follows from $2m\le2^m$.
\end{proof}

\begin{proof}[Proof of the lower bound in Theorem~\ref{th:bounds}]
Suppose $n\ge2^{4\cdot2^k}$. In any infinite word on at most $k$
letters, choose a recurring factor of length $N_k$ by the pigeonhole
principle. Inside it, take a shortest good factor $U$ of length at least
$n$. It too recurs.

Delete the last letter of $U$. By minimality, the remaining prefix
satisfies Lemma~\ref{lem:partition} with $j=k$, so it has a partition
into at most $n-2$ pieces. Restore the last letter as a singleton.
Every singleton now has separated copies in $U$, by goodness.
Furthermore, if a piece has two separated copies, so does each
nonempty factor of that piece, by using corresponding positions
in the two copies. We can therefore split pieces one at a time until
there are exactly $n$, since $|U|\ge n$.
Lemma~\ref{lem:pieces} proves
\begin{equation}\label{eq:lower}
        n\ge 2^{4\cdot2^k}\quad\Longrightarrow\quad\lambda(K_n)>k.
\end{equation}
Taking $k=\lambda(K_n)$, finite by Section~\ref{sec:zimin}, gives
$n<2^{4\cdot2^k}$. Taking base-two logarithms twice gives
$\lglog n<k+2$.
\end{proof}
\newpage
\section{An explicit avoiding word}\label{sec:upper}

We imitate the Zimin words on a finite alphabet. Even positions record
partial information about the index of the Zimin letter. Odd positions
help keep equal factors far apart.

\subsection{The letters at odd and even positions}

Number positions starting at one. For a positive integer $i$, let
the \emph{valuation} $\nu_2(i)$ be the largest $a$ such that $2^a$ divides $i$.
The letter at position $i$ of any Zimin word long enough to contain
it is $z_{1+\nu_2(i)}$, by the recursion.
For our fixed $n\ge3$ put
\[
 g=\lfloor\log_2 n\rfloor,\qquad r=g+5,\qquad M=8n+1,\qquad
 h=g+3+\lceil\log_2 r\rceil.
\]
Two useful inequalities are $M<2^{r-1}$ and $4rn<2^h$.
Indeed $n\le2^{g+1}-1$ and $2^{\lceil\log_2 r\rceil}\ge r$.

First form an auxiliary word $b=b_0b_1\cdots$ on $\{0,1,2\}$,
indexed from zero. For $j=0,1,\ldots$, concatenate in order the
length-$r$ blocks
\[
             2\,\operatorname{bin}_{r-1}(j\bmod M),
\]
where the symbol $2$ is followed by the binary expansion of $j\bmod M$
padded on the left with zeros to give $r-1$ digits. Here and below
a residue modulo a positive integer is taken in the range from zero
to one less than the modulus.

Every length-$2r$ factor of $b$ contains a complete block. Its $2$
marks the block start and the next $r-1$ letters give the block number
modulo $M$. Thus equal factors of length at least $2r$ start at
positions congruent modulo $rM$.

Define $w=w_1w_2\cdots$ by the following table. Symbols from different
rows are distinct. In particular the two rows recording a parity use
disjoint pairs of letters.
\begin{center}
\renewcommand{\arraystretch}{1.18}
\begin{tabular}{@{}llr@{}}
\hline
Position $i$ & Information in $w_i$ & Letters available \\
\hline
$i=2j+1$ & $(i\bmod 21, b_j)$ & $63$ \\
$i$ even, $\nu_2(i)<g$ & $\nu_2(i)\bmod 2$ & $2$ \\
$g\le\nu_2(i)<h$ & $\nu_2(i)$ & $h-g$ \\
$\nu_2(i)\ge h$ & $\nu_2(i)\bmod 2$ & $2$ \\
\hline
\end{tabular}
\end{center}
Every letter determines the parity of $\nu_2(i)$, since $\nu_2(i)=0$
at odd positions. The only part of the alphabet that grows with $n$
is the set of exact values $g,\ldots,h-1$.

\begin{lemma}\label{lem:distance}
Suppose two equal factors of $w$ of length $L$ start a positive
distance $p$ apart. Put $s=\nu_2(p)$. Then
\begin{enumerate}[label=\textup{(\roman*)}]
\item $L<4\cdot2^s$,
\item if $L\ge2$, then $p$ is even, $21\mid p$, and $p>5L$,
\item if $L\ge4r$, then $p>2nL$.
\end{enumerate}
\end{lemma}
\begin{proof}
If $L\ge2^{s+2}$, the first interval contains an $i$ congruent
to $2^{s+1}$ modulo $2^{s+2}$. Then $\nu_2(i)=s+1$ whereas
$\nu_2(i+p)=s$. The two letters record opposite parities, proving
\textup{(i)}.

For $L\ge2$, an odd position is matched with an odd position with
the same residue modulo $21$. Thus $p$ is even and divisible by
$21$. As $21$ is odd, $p\ge21\cdot2^s>21L/4>5L$.

For $L\ge4r$, reading the second coordinates at odd positions gives
two equal factors of $b$ of length at least $2r$ whose starts are
$p/2$ apart. Hence $M\mid p$. Since $M$ is odd,
$p\ge M2^s>ML/4>2nL$.
\end{proof}

\newpage
\subsection{Excluding an occurrence}

We first use the common variables $G,H$ to show that all the words
in $\E$ have images of the same length $S$. This puts an upper bound
on the distance between the copies of $X_i$ in $X_iT_iX_i$.
If $S$ is large, the longest image of an $X_i$ already contradicts
this bound. Otherwise we use the piece containing a position of
high valuation.

\begin{proof}[Proof of the upper bound in Theorem~\ref{th:bounds}]
Suppose $K_n$ occurs in $w$. Again write the variables for their
images. Set
\[
                 S=\max_{E\in\E}|E|,\qquad t=\lfloor\log_2 S\rfloor .
\]
We have $S\ge|B|\ge n\ge3$.

\smallskip\noindent
\emph{All words in $\E$ have length $S$.}
Choose an $E$ of length $S$. The three displayed copies of $E$ in
$EGEHE$ have successive starting distances $S+|G|$ and $S+|H|$.
Lemma~\ref{lem:distance}\textup{(ii)} gives $|G|,|H|>4S$.
By part~\textup{(i)}, the distance $p>0$ between any two starts of
$G$ satisfies
\[
                    2^{\nu_2(p)}>|G|/4>S\ge 2^t.
\]
Thus all starts of $G$ are congruent modulo $2^{t+1}$, and the same
holds for $H$. In the factors $GEH$ the distance from the start
of $G$ to the start of $H$ is $|G|+|E|$. Subtracting the two fixed
residues shows that all lengths $|E|$ are congruent modulo $2^{t+1}$.
Since they lie between $1$ and $S<2^{t+1}$, they are equal.

In particular, $|B|=S$ and $|T_i|\le S-2$ for every $i$.
In the fragment image $X_iT_iX_i$ the two copies of $X_i$ start
at distance
\begin{equation}\label{eq:distance}
                    p_i=|X_i|+|T_i|<2S .
\end{equation}

\smallskip\noindent
\emph{Case $S\ge4rn$.}
Take a longest $X_i$ in $B$. Then $|X_i|\ge S/n\ge4r$, so
Lemma~\ref{lem:distance}\textup{(iii)} gives $p_i>2n|X_i|\ge2S$,
contrary to \eqref{eq:distance}.

\smallskip\noindent
\emph{Case $n\le S<4rn$.}
Now $g\le t<h$. In a copy of $B$ in $w$, choose a position divisible
by $2^t$. One exists since $|B|=S\ge2^t$. It lies in some $X_i$.
Consider the corresponding position in each displayed copy of $X_i$
in $X_iT_iX_i$. Their difference is $p_i$.

Both positions carry the letter selected in $B$. By the table,
they have either the same exact valuation $a$ with
$t\le a<h$, or both have valuation at least $h$. In the first case
both are odd multiples of $2^a$, and in the second both are multiples
of $2^h$. Thus in either case $2^{t+1}\mid p_i$.
If $|X_i|=1$, this is impossible because $p_i\le S-1<2^{t+1}$.
If $|X_i|\ge2$, then $21\mid p_i$ as well, giving
$p_i\ge21\cdot 2^{t+1}>2S$. This again contradicts
\eqref{eq:distance}.

The word $w$ therefore avoids $K_n$. The alphabet in the table has
size
\[
              67+h-g=70+\lceil\log_2 r\rceil
                       <74+\lglog n,
\]
since $r=\lfloor\log_2 n\rfloor+5<8\log_2 n$ for $n\ge3$.
\end{proof}

The interval $[g,h)$ of exact valuations is what determines the
order of the upper bound. Only lengths $n\le S<4rn$ require these
valuations. They give a range of about $\log_2 r$ possible values of
$\lfloor\log_2 S\rfloor$, and $r$ itself grows like $\log_2 n$.

\newpage
\section{Prescribing the index}\label{sec:prescribe}

We now prove Theorem~\ref{th:exact}. The two sides of the argument
use the same length $m$. On $k$ letters we read disjoint blocks of
length $m$ as new letters. On $k+1$ letters we need to recover a
source letter from \emph{every} interval of length $m$, including
those that straddle a block boundary. This is where the bounded
number of symbols at odd positions in Section~\ref{sec:upper} is useful.

\subsection{Replacing variables by words}

For a formula $F$ and $m\ge1$, let $F^{[m]}$ be obtained by replacing
every occurrence of a variable $X$ by the same word of $m$ new
variables $X^{(1)}\cdots X^{(m)}$. The new variables are distinct
for different pairs $(X,j)$. An occurrence of $F^{[m]}$ is equivalent
to an occurrence of $F$ with every variable image of length at
least $m$. Indeed, we can concatenate the $m$ images, and conversely
we can choose a partition of each long image into $m$ nonempty pieces
and use it consistently.

For positive integers $k,m$,
\begin{equation}\label{eq:expansion}
      \lambda(F)>k^m\quad\Longrightarrow\quad\lambda(F^{[m]})>k.
\end{equation}
To see this, partition any infinite word on $k$ letters into disjoint
blocks of length $m$. Regard these blocks as letters of an alphabet
of size $k^m$. An occurrence of $F$ in this sequence of blocks
expands to an occurrence of $F$ in the original word with each
image of length at least $m$.

\subsection{Choosing the parameters}

Fix $q\ge2$ and set $k=q-1$. Choose a positive integer $s$ with
\[
                      q^s\ge64,\qquad q^s> k^{s+1}.
\]
This is possible since $q/k>1$. Now, choose a positive integer $\ell$
such that, on putting $m=(\ell+3)(s+1)+1$, we have
\begin{equation}\label{eq:capacity}
                          q^{s\ell}\ge k^m+76 .
\end{equation}
Indeed, $q^{s\ell}/k^m=(q^s/k^{s+1})^\ell/k^{3(s+1)+1}$
tends to infinity. The first admissible integer can be taken in
each choice. Set
\[
                       n=2^{\,2^{k^m+2}} .
\]
By \eqref{eq:lower} with $k^m$ in place of $k$, we have
$\lambda(K_n)>k^m$. Hence \eqref{eq:expansion} gives
$\lambda(K_n^{[m]})>k$. To prove equality with $q=k+1$, it remains
to construct an infinite word on $q$ letters avoiding $K_n^{[m]}$.

\subsection{Encoding the avoider}

Let $w=w_1w_2\cdots$ be the word constructed in Section~\ref{sec:upper}
for this $n$. It avoids $K_n$. Since $\lglog n=k^m+2$, its alphabet
has size less than $k^m+76$ by the count at the end of
Section~\ref{sec:upper}. Only $63$ letters are available at odd positions.
We encode $w$ over $\Sigma=\{0,1,\ldots,q-1\}$.

\begin{itemize}
\item Assign distinct words of length $s$ over $\Sigma$ to the
odd-position letters of $w$ and one extra symbol $\ast$.
Let $A_i$ encode $w_i$ when $i$ is odd and $\ast$ when $i$ is even.
\item By \eqref{eq:capacity}, assign distinct words of length $s\ell$
to the even-position letters. Let $D_i$ encode the letter at the even
position among $i,i+1$. Thus
\[
                         D_{i-1}=D_i\quad\text{for even }i.
\]
Write $D_i=D_{i,1}\cdots D_{i,\ell}$ with each part of length $s$.
\end{itemize}
Both assignments can, for example, use the words in lexicographic
order after fixing an order on the source letters.

The encoded word is $y=C_1 C_2\cdots$, with the following
length-$m$ blocks. Parentheses only indicate groups of positions.
\begin{equation}\label{eq:code}
 C_i=0^{s+1}\,(1A_i)\,(1D_{i,1})\cdots(1D_{i,\ell})\,(1A_{i+1})\,1 .
\end{equation}
The \emph{marker} $0^{s+1}$ consists of $s+1$ consecutive zeros.
The \emph{fields} $A_i,D_{i,1},\ldots,D_{i,\ell},A_{i+1}$ have length $s$.
Each is preceded and followed by a fixed $1$.

Assign the output $w_i$ to the first position of $C_i$, and assign
$\eps$ to every other position. The output of an interval is the
concatenation of its positional outputs. This assignment initially
depends on the positions in $y$.

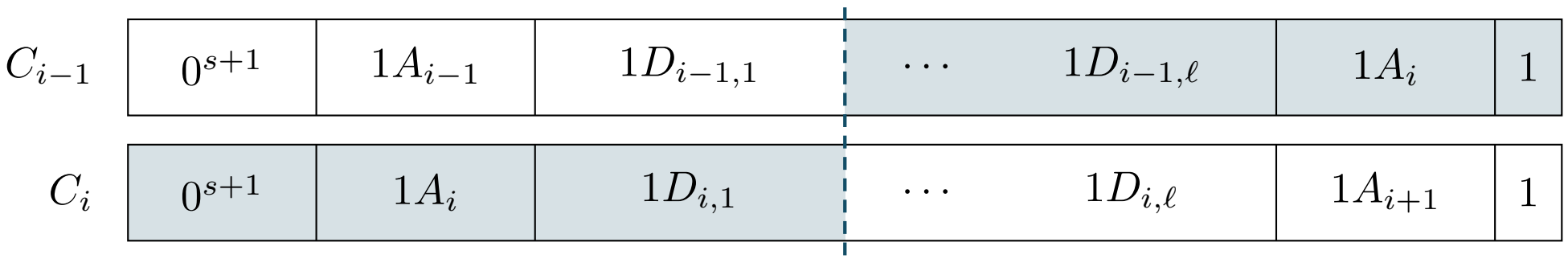
\begin{figure}[ht]
\centering
\begin{tikzpicture}[x=1cm,y=1cm,every node/.style={font=\small}]
\fill[link!17] (5.9,0.12) rectangle (11.8,.91);
\fill[link!17] (0,-.91) rectangle (5.9,-.12);
\foreach \y/\c/\a/\d/\b in {.515/{i-1}/{i-1}/{i-1}/{i},-.515/{i}/{i}/{i}/{i+1}} {
 \node[anchor=east] at (-.15,\y) {$C_{\c}$};
 \draw (0,\y-.395) rectangle (11.8,\y+.395);
 \foreach \x in {1.55,3.35,9.45,11.25}
   \draw (\x,\y-.395) -- (\x,\y+.395);
 \node at (.775,\y) {$0^{s+1}$};
 \node at (2.45,\y) {$1 A_{\a}$};
 \node at (4.62,\y) {$1D_{\d,1}$};
 \node at (6.6,\y) {$\cdots$};
 \node at (8.26,\y) {$1D_{\d,\ell}$};
 \node at (10.35,\y) {$1 A_{\b}$};
 \node at (11.525,\y) {$1$};
}
\draw[link,densely dashed,thick] (5.9,-1.03) -- (5.9,1.03);
\end{tikzpicture}
\caption{The shaded suffix of $C_{i-1}$ followed by the shaded prefix
of $C_i$ forms a length-$m$ interval. Both copies of $A_i$ are
visible here. When $i$ is even the two middle parts agree, so the
shaded portions together determine all of $D_i$.}
\label{fig:code}
\end{figure}

\begin{lemma}\label{lem:decode}
Any two equal factors of $y$ of length at least $m$ have the same
nonempty output.
\end{lemma}
\begin{proof}
Consider first an interval of exactly $m$ positions. It contains the
start of exactly one block, say $C_i$. Reading the interval cyclically,
there is exactly one occurrence of $0^{s+1}$. Indeed, the fixed
separating ones in \eqref{eq:code} are in the same positions modulo
$m$ in all blocks, and every other group between them has length $s$.
Thus we can locate the start of $C_i$ from the interval itself,
even if the run of zeros crosses the ends of the interval.

If the marker begins at the first position of the interval, we have
the whole block $C_i$, and its fields determine $w_i$. Otherwise
$i\ge2$ and the interval consists of a suffix of $C_{i-1}$ followed
by a prefix of $C_i$ (Figure~\ref{fig:code}). We know the length
of this prefix from the location of the marker.

Rotate the interval to begin at the marker. In this order we have
the prefix of $C_i$ followed by the complementary suffix of $C_{i-1}$,
so all fields are in their usual positions. The first field of $C_i$
and the last field of $C_{i-1}$ both contain $A_i$. If the prefix
ends before the first field is complete, the suffix includes the
entire last field. Thus $A_i$ can always be read in full.

If $A_i$ encodes an odd-position letter, that letter is $w_i$.
Otherwise $i$ is even. By $D_{i-1}=D_i$, each position in the
middle fields gives the correct digit of $D_i$ regardless of which
block supplied it. This recovers $w_i$ also in this case.
The interval determines both its unique nonempty output and the
position producing it.

In any longer interval, every position belongs to some length-$m$
subinterval. Corresponding subintervals of equal factors therefore
give equal outputs at each position. Every interval of length at
least $m$ contains a block start, so its output is nonempty.
\end{proof}

If $K_n^{[m]}$ occurred in $y$, we would have an occurrence of
$K_n$ with all its variable images of length at least $m$.
By Lemma~\ref{lem:decode}, each image would have a well-defined
nonempty output. Outputs concatenate across adjacent intervals,
and the output of any interval of $y$ is a factor of $w$. Assigning
these outputs to the variables would give an occurrence of $K_n$
in $w$, a contradiction. This proves
$\lambda(K_n^{[m]})=q$.

\newpage
\subsection{A morphism of constant length two}\label{sec:morphic}

A \emph{fixed point} of a morphism $\mu$ is an infinite word $x$
satisfying $\mu(x)=x$, where letters are replaced by their images
in order. If $\mu(a)$ begins with $a$ and the lengths $|\mu^j(a)|$
tend to infinity, the nested prefixes $\mu^j(a)$ define a fixed
point. A coding of a fixed point obtained this way is called a
\emph{morphic word}. We give such a description of $y$ using a
$2$-uniform morphism.

Retain $r,M,h$ from Section~\ref{sec:upper}. For $j\ge1$ put
\[
  \beta_j=(j\bmod (42rM),\ \min\{\nu_2(j),h\},\ \nu_2(j)\bmod2),
\]
and let $\beta_0$ be a separate symbol. Each $\beta_j$ for $j\ge1$
determines $w_j$. Indeed, at odd $j$ its first coordinate determines
$j\bmod21$ and $(j-1)/2\bmod rM$, and $b$ has period $rM$.
At even $j$ the last two coordinates suffice.
The symbol $\beta_0$ lets us start the fixed point at index zero
while $w$ is indexed from one.

The two symbols $\beta_{2j},\beta_{2j+1}$ are determined by
$\beta_j$. For $j\ge1$ this follows from
$\nu_2(2j)=\nu_2(j)+1$ and $\nu_2(2j+1)=0$, and for $j=0$ the two
symbols are fixed. Let $\tau_j=(\beta_j,\beta_{j+1},\beta_{j+2})$
for $j\ge0$. There are finitely many such triples, and
\[
                   \mu(\tau_j)=\tau_{2j}\tau_{2j+1}
\]
is well defined. Indeed, the three entries of $\tau_j$ determine
$\beta_{2j},\ldots,\beta_{2j+5}$, which include all the entries of
both triples on the right. The fixed point
$\tau_0\tau_1\cdots$ starts with $\tau_0$ and is obtained by iterating $\mu$
on $\tau_0$. The triple $\tau_j$ determines $w_{j+1},w_{j+2}$ and hence
$C_{j+1}$. Thus the $m$-uniform morphism $\tau_j\mapsto C_{j+1}$
produces $y$.

To obtain a coding, replace each triple $\tau$ by
$P(\tau)=(\tau,1)\cdots(\tau,m)$, with $P$ extended by concatenation.
Map $(\tau,a)$ to the two consecutive symbols in positions $2a-1,2a$
of $P(\mu(\tau))$. The resulting $2$-uniform morphism $\rho$ satisfies
\[
                        \rho(P(\tau))=P(\mu(\tau)).
\]
It therefore fixes $P(\tau_0\tau_1\cdots)$, which is generated by
iterating $\rho$ on $(\tau_0,1)$.
Coding $(\tau_j,a)$ by the $a$th letter of $C_{j+1}$ gives $y$,
as required. All these finite alphabets and maps can be computed
by starting with $\tau_0$ and repeatedly adding both letters of
$\mu(\tau)$ for each triple $\tau$ already present until no new
triple appears. This proves Theorem~\ref{th:exact}.\hfill$\square$
\section{Three distinct variables per fragment}\label{sec:triples}

Theorem~\ref{th:triples} gives unbounded finite indices with all
fragments of length three. The length threshold is sharp. A result of
Cassaigne, recorded in \cite[Proposition~1.7.6]{clark}, gives
$\lambda(F)\le4$ for every avoidable formula all of whose fragments
have length two. Fragments of length one impose no restriction
on occurrences in an infinite word, since a variable occurring only
in such a fragment can be sent to any letter of the word. Ochem and
Rosenfeld \cite[Theorem~21]{nice} extended the bound of four to
avoidable formulas in which every fragment has length two or is
of the form $XYX$.

We give each occurrence of a variable in the original formula its
own name. Two requirements must then be met. For each fragment,
the entire sequence of images in order must form a single factor.
All names for the same original variable must have equal images,
whether they occur in one fragment or in several. For the avoidability argument it is
enough to enforce these requirements in Zimin words.

\newpage
\subsection{The construction}

Given a formula $F$, create a new variable for each position of
each fragment. We call these the \emph{labels}. Form the following
disjoint directed graphs.
\begin{enumerate}
\item For each fragment take a directed path with one edge for
each position, labelled by the corresponding new variable in order.
\item For each original variable take two new vertices and one edge
from the first to the second for each position occupied by that
variable. Give the edge the label already assigned to that position.
\end{enumerate}
Thus each label occurs on two edges in different graphs. Edges with
the same initial and final vertices are called parallel.

\begin{figure}[ht]
\centering
\begin{tikzpicture}[x=1cm,y=1cm,>=Stealth,vertex/.style={circle,fill=black,inner sep=1.65pt},
 edge/.style={->,semithick,shorten >=2.3pt,shorten <=1.7pt},
 every node/.style={font=\small}]
\foreach \i in {0,...,4} \node[vertex] (a\i) at (1.23*\i,0) {};
\foreach \i/\j/\lab in {0/1/1,1/2/2,2/3/3,3/4/4}
 \draw[edge] (a\i) -- node[above=2pt] {$V_{\lab}$} (a\j);
\node[vertex] (b1) at (6.2,0) {};
\node[vertex] (b2) at (8.25,0) {};
\draw[edge] (b1) to[bend left=27] node[above] {$V_1$} (b2);
\draw[edge] (b1) to[bend right=27] node[below] {$V_3$} (b2);
\node[vertex] (c1) at (10.15,0) {};
\node[vertex] (c2) at (12.2,0) {};
\draw[edge] (c1) to[bend left=27] node[above] {$V_2$} (c2);
\draw[edge] (c1) to[bend right=27] node[below] {$V_4$} (c2);
\node at (2.46,-1.03) {Fragment $ABAB$};
\node at (7.225,-1.03) {Variable $A$};
\node at (11.175,-1.03) {Variable $B$};
\end{tikzpicture}
\caption{The graphs for $F=\{ABAB\}$. The path records the order of
the four positions. In a Zimin word the parallel edges will force
$V_1,V_3$ to have equal images, and likewise $V_2,V_4$.}
\label{fig:graph}
\end{figure}
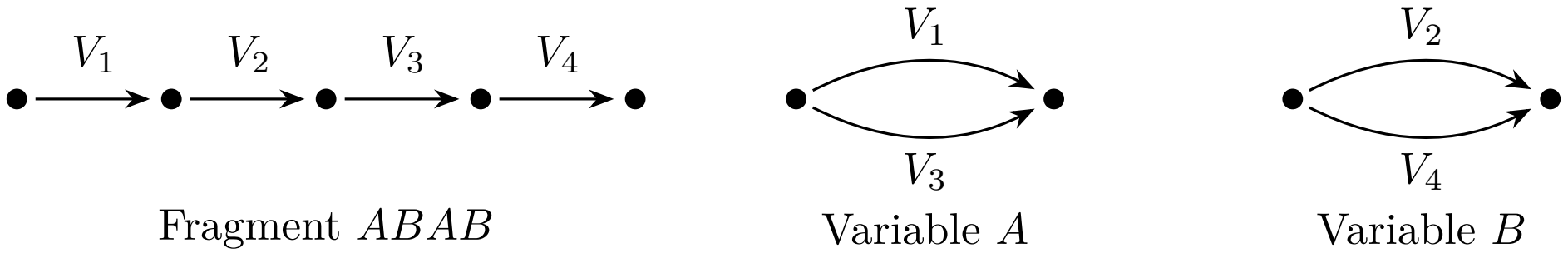

An \emph{incidence} is an edge together with one of its endpoints.
At a vertex $v$ with $a$ incident edges, number its incidences from
$1$ to $a$ in any order. Introduce the auxiliary variables
\[
                  p_0,\ldots,p_{2a},\qquad r_1,\ldots,r_a .
\]
These names are local to $v$. Variables at different vertices are
distinct and all are different from the labels. For each incidence
$i$ at this vertex, put the following three fragments into $F'$.
\begin{equation}\label{eq:local}
 p_{2i-2}\,r_i\,p_{2i-1},\qquad
 p_{2i-1}\,r_i\,p_{2i},\qquad
 p_{2i}\,r_i\,p_{2i-2}.
\end{equation}
Associate the pair $(p_{2i-1},r_i)$ with the incidence.
For every directed edge with label $V$, let $(p,r)$ and $(q,s)$ be
its associated pairs at the initial and final vertices, respectively.
Add the two fragments
\begin{equation}\label{eq:edge}
                              pVs,\qquad rVq.
\end{equation}
Equations \eqref{eq:local} and \eqref{eq:edge} specify all fragments
of $F'$.

The role of a vertex is to specify a cut. In Section~\ref{sec:recur}
we start with cuts in known words and assign images to the auxiliary
variables. In Section~\ref{sec:recover} we reverse the process. The
auxiliary images determine a cut for each vertex, and every edge
label is the word between the cuts at its endpoints.

Every fragment has three distinct variables. Each $r_i$ occurs three
times in \eqref{eq:local} and once in \eqref{eq:edge}. Each odd-indexed
$p$ occurs twice locally and once on an edge. Each even-indexed $p$
occurs twice or four times locally and nowhere else. Each label occurs
twice on each of its two edges. In particular, if $F$ has $N$ positions
in total then the $2N$ edges and $4N$ incidences yield $16N$ fragments.

\newpage
\subsection{The index cannot decrease}\label{sec:recur}

We use the following elementary observation. Given an infinite word
$w$ on a finite alphabet, there is an infinite word $y$ on the same
alphabet every factor of which recurs in $w$. Starting with the empty
prefix, extend an infinitely recurring prefix by a letter that follows
it infinitely often. Such a letter exists by the pigeonhole principle.
Every finite factor of the resulting $y$ lies in one of these prefixes.

Suppose $F$ occurs in every infinite word on a given finite alphabet.
Fix such a word $w$. Apply the observation twice to obtain $y,z$
such that every factor of $z$ recurs in $y$, and every factor of
$y$ recurs in $w$. Take an occurrence of $F$ in $z$. Give each
label the image of the variable in its original position.

Consider one of the graphs. In a path, let $U$ be the image of the
fragment. In a graph for an original variable, let $U$ be its image.
At each vertex $v$ there is a cut $U=A_v B_v$ such that an edge from
$v$ to $v'$ with label image $x$ satisfies
\begin{equation}\label{eq:realize}
                         U=A_v x B_{v'} .
\end{equation}
For a path these are the successive cuts between images, including
the two ends. For parallel edges use the cuts at the two ends of $U$.

\begin{figure}[ht]
\centering
\begin{tikzpicture}[x=1cm,y=1cm,every node/.style={font=\small}]
\foreach \x in {0,3.55,7.10,10.65} {
  \fill[link!8] (\x,0) rectangle (\x+2.55,.76);
  \draw (\x,0) rectangle (\x+2.55,.76);
  \foreach \y in {.85,1.70}
    \draw[link,densely dashed] (\x+\y,0) -- (\x+\y,.76);
  \node at (\x+.425,.38) {$A_v$};
  \node at (\x+1.275,.38) {$x$};
  \node at (\x+2.125,.38) {$B_{v'}$};
}
\foreach \x/\lab in {2.55/t,6.1/u,9.65/t} {
  \draw (\x,0) rectangle (\x+1,.76);
  \node at (\x+.5,.38) {$\lab$};
}
\draw[semithick,link] (.85,.82) -- (.85,1.12) -- (8.80,1.12) -- (8.80,.82);
\node[fill=white,inner sep=2pt] at (4.825,1.12) {$pVs$};
\draw[semithick,link] (4.40,-.06) -- (4.40,-.36) -- (12.35,-.36) -- (12.35,-.06);
\node[fill=white,inner sep=2pt] at (8.375,-.36) {$rVq$};
\end{tikzpicture}
\caption{The two fragments for the edge from $v$ to $v'$.
Each shaded rectangle is a copy of $U=A_v x B_{v'}$.
Both indicated factors start at the cut for $v$ and end at
the cut for $v'$ two copies later. The drawing is schematic,
as $A_v$ or $B_{v'}$ may be empty.}
\label{fig:four}
\end{figure}
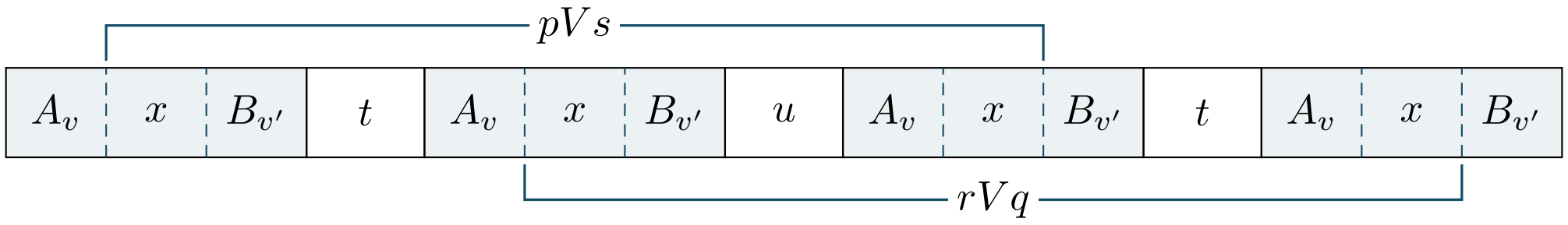

Since $U$ occurs in $z$, two separated copies in $y$ give a factor
$UtU$ with $t\ne\eps$. Two separated copies of this factor in $w$ give
\begin{equation}\label{eq:four}
                        U\,t\,U\,u\,U\,t\,U
                          \qquad (u\ne\eps).
\end{equation}
At $v$, assign $B_v t A_v$ to every $p$ and $B_v u A_v$ to every $r$.
These are the words from the cut for $v$ in one copy of $U$ to the
same cut in the next copy, across the gap $t$ or $u$. Both are nonempty.
Each fragment in \eqref{eq:local} has image
\[
 (B_v t A_v)(B_v u A_v)(B_v t A_v)=B_v t U u U t A_v ,
\]
a factor of \eqref{eq:four}. For an edge from $v$ to $v'$, use
\eqref{eq:realize} to compute the images of \eqref{eq:edge},
as shown in Figure~\ref{fig:four}.
\[
\begin{aligned}
 pVs &\longmapsto (B_v t A_v)\, x\, (B_{v'} u A_{v'})
                                  = B_v t U u A_{v'},\\
 rVq &\longmapsto (B_v u A_v)\, x\, (B_{v'} t A_{v'})
                                  = B_v u U t A_{v'}.
\end{aligned}
\]
Both are factors of \eqref{eq:four}. The auxiliary variables are private
to the graph, so these choices can be made independently for all graphs.
This proves $\lambda(F')\ge\lambda(F)$, including the case
$\lambda(F)=\infty$.

\clearpage
\subsection{Recovering the original formula in a Zimin word}\label{sec:recover}

Since $|Z_d|=2^d-1$, its cuts have coordinates $0,\ldots,2^d-1$.

We record two facts about a Zimin word $Z_J$ for $1\le d\le J$.
\begin{enumerate}[label=\textup{(\roman*)}]
\item A factor $U$ of rank at least $d$ has fixed starting and ending
cut residues modulo $2^d$. Denote these by $b(U)$ and $e(U)$.
Indeed, a letter $z_j$ with $j\ge d$ at a fixed offset in $U$
occurs only at positions congruent to $2^{j-1}$ modulo $2^j$.
\item A factor of rank at most $d$ lies in one of the copies of
$Z_d$ separated by the letters of larger index. These copies start
at cuts divisible by $2^d$. Such a factor has length at most
$2^d-1$, and its cut residues in that occurrence are its actual
cut coordinates within that copy of $Z_d$.
\end{enumerate}
In particular a factor of rank exactly $d$ has distinct starting
and ending cut residues.

Suppose $F'$ occurs in $Z_J$, and write each variable for its image.
Work in one graph at a time. Let $D$ be the largest rank of an edge
label in the graph and let $a$ be the least rank of an auxiliary
variable there. We claim that $a>D$. To prove it, put
\[
                         d=\min(D,a).
\]
This choice ensures that all auxiliary images have fixed cut residues
modulo $2^d$, as does at least one edge label.

At each vertex $v$, the local fragments \eqref{eq:local} force two
common residues
\[
 \alpha_v=e(p_j)=b(r_i),\qquad
 \beta_v=b(p_j)=e(r_i)
\]
for all its $p_j,r_i$. Indeed, each of the three $p$'s for incidence
$i$ precedes $r_i$ once and follows it once, and consecutive
incidences share an even-indexed $p$.

For an edge from $v$ to $v'$ labelled $V$, the two fragments
$pVs$ and $rVq$ of \eqref{eq:edge} give
\begin{equation}\label{eq:cuts}
 \alpha_{v'}\equiv\alpha_v+|V|,\qquad
 \beta_{v'}\equiv\beta_v+|V|\pmod{2^d}.
\end{equation}
These congruences use only the cuts of the auxiliary images, even
when $V$ has rank below $d$. Subtraction shows that $\alpha_v-\beta_v$
is constant modulo $2^d$ throughout the graph, which is connected when directions
are ignored.

Some edge label has rank $D\ge d$. Its starting cut residue is fixed,
so the two occurrences immediately after $p$ and after $r$ give
$\alpha_v=\beta_v$ at its initial vertex. Hence the two residues
coincide at every vertex. Each auxiliary image now has the same
starting and ending cut residues. By \textup{(ii)} none can have
rank exactly $d$. Thus $a>d$, so $d=D$ as claimed.

We can now interpret the residues as cuts in a single word.
At each vertex let $c_v$ be the representative of the common residue
in $\{0,\ldots,2^d-1\}$. Every edge label $V$ has rank at most $d$.
In the occurrence of $pVs$ the image of $V$ therefore lies in a
copy of $Z_d$. By \textup{(ii)} the starting cut of $V$ in that copy
has coordinate $c_v$. Hence $0\le c_v+|V|\le 2^d-1$. There is only
one integer in this range with residue $c_{v'}$, so \eqref{eq:cuts}
gives
\[
                      c_{v'}=c_v+|V|
\]
as integers, and $V$ is exactly the word between these two cuts of $Z_d$.

Parallel edges now have equal images, and the images along each path
concatenate to a factor of $Z_d$. The first conclusion gives a single
image for each original variable. The second realizes all original
fragments in $Z_J$, since each $Z_d$ used here is a prefix of $Z_J$.
Thus an occurrence of $F'$ in a Zimin word gives one of $F$.
Zimin's characterization proves that $F'$ is avoidable whenever
$F$ is. This completes the proof of Theorem~\ref{th:triples}.
\hfill$\square$
\newpage
\section{One exception to niceness}\label{sec:nice}

A formula is \emph{nice} if for each variable there is a fragment
in which it occurs at least twice. Ochem and Rosenfeld \cite[Conjecture~8]{nice}
conjectured that every nice formula has index at most three. We
record how the situation changes when one exception is allowed.

\begin{corollary}\label{cor:nice}
Every integer $q\ge2$ is the index of a formula having exactly one
variable that occurs at most once in each fragment. Finite indices
are unbounded even when every fragment has the form $ABCDEJABCDE$,
with six distinct variables within the fragment and the same $J$
throughout the formula.
\end{corollary}
\begin{proof}
For each fragment $P$ of a formula $F$, introduce two new variables
$A_P,B_P$ private to $P$. With one further new variable $J$ common
to all fragments, replace $P$ by
\[
                      (A_P P B_P)\,J\,(A_P P B_P).
\]
Here $J$ is the only exceptional variable. The construction preserves
the index. Every word avoiding $F$ avoids the new formula, since each
old fragment is a factor of a new one.

Conversely, suppose $F$ occurs in every infinite word on a given
finite alphabet. Given any such word $w$, choose $y$ with every
factor recurring in $w$ as in Section~\ref{sec:recur}. Take an
occurrence of $F$ in $y$, and a finite prefix of $y$ containing
all its fragment images. This prefix recurs in $w$. By the
pigeonhole principle some extension $U$ by one letter on each
side also recurs in $w$. For each $P$, take as $A_P,B_P$ the
nonempty margins in $U$ around its chosen image. Two separated
copies of $U$ supply a common gap for $J$.

Apply this construction to Theorem~\ref{th:exact} for the first
assertion and to the formulas supplied by Theorem~\ref{th:triples}
from $K_n$ for the second.
\end{proof}

\section*{Use of generative AI}
I posed the question of an avoidable formula of index at
least six and requested explicit bounds. The mathematical constructions,
proofs and manuscript were generated by OpenAI's ChatGPT in the
ensuing dialogue. No computer search is needed to verify the proofs.
I take full responsibility for the contents of this article.

\end{document}